\documentclass[11pt, amsfonts]{amsart}

\usepackage{amsmath,amssymb,amsthm,enumerate,comment}
\usepackage[all]{xy}
\usepackage{color}
\usepackage{graphicx}
\usepackage[T1]{fontenc}
\usepackage[colorlinks=true]{hyperref}
\usepackage{mathrsfs}

\SelectTips{eu}{12}

\theoremstyle{definition}
\newtheorem{theorem}{Theorem}[section]
\newtheorem{definition}[theorem]{Definition}
\newtheorem{lemma}[theorem]{Lemma}
\newtheorem{proposition}[theorem]{Proposition}
\newtheorem{corollary}[theorem]{Corollary}

\newtheorem{remark}[theorem]{\rm Remark}

\newtheorem{question}[theorem]{Question}

\makeatletter
\@addtoreset{equation}{section} 
\makeatother

\DeclareMathOperator{\id}{id}

\DeclareMathOperator{\Hom}{Hom}
\DeclareMathOperator{\Homeo}{Homeo}
\DeclareMathOperator{\Diff}{Diff}

\newcommand{\RR}{\mathbb{R}}
\newcommand{\QQ}{\mathbb{Q}}
\newcommand{\ZZ}{\mathbb{Z}}

\newcommand{\GG}{\Gamma}

\newcommand{\FFF}{\mathscr{F}}

\newcommand{\III}{\mathcal{I}}

\newcommand{\dr}{\mathrm{dR}}
\newcommand{\univ}{\mathrm{univ}}
\newcommand{\CW}{\mathrm{CW}}

\newcommand{\HHH}{\mathrm{H}}

\newcommand{\tM}{\widetilde{M}}
\newcommand{\tX}{\widetilde{X}}

\renewcommand{\th}{\widetilde{h}}
\newcommand{\tdbdd}{\widetilde{d}(\text{bounded})}
\newcommand{\bE}{\overline{E}}
\newcommand{\bq}{\overline{q}}

\newcommand{\pr}{\mathrm{pr}}

\newcommand{\AAA}{\mathscr{A}}
\newcommand{\XXX}{\mathfrak{X}}
\newcommand{\tzeta}{\widetilde{\zeta}}
\newcommand{\vol}{\mathrm{vol}}
\newcommand{\ba}{\overline{a}}

\makeatletter
\@namedef{subjclassname@2020}{%
  \textup{2020} Mathematics Subject Classification}
\makeatother

\title[Weak boundedness of characteristic classes]{Weak boundedness of characteristic classes for foliated sphere bundles}
\author{Shuhei Maruyama}
\address{School of Mathematics and Physics, College of Science and Engineering, Kanazawa University, Kakuma-machi, Kanazawa, Ishikawa, 920-1192, Japan}
\email{smaruyama@se.kanazawa-u.ac.jp}


\begin{document}

\begin{abstract}
  Monod and Nariman proved that the Euler class and the first Pontryagin class for foliated oriented $S^3$-bundles are unbounded, and Nariman asked whether the Euler class is hyperbolic in the sense of Gromov. 
  In this paper, we prove the weak boundedness of the Euler class for foliated oriented sphere bundles, which implies its hyperbolicity and hence answers the question of Nariman.
  We also show the weak boundedness, and hence the hyperbolicity, of the Pontryagin classes for foliated oriented smooth sphere bundles.
  Furthermore, we prove that the Pontryagin classes vanish for foliated smooth sphere bundles with volume-preserving holonomy.
\end{abstract}

\maketitle

\section{Introduction}
Let $X$ be a paracompact Hausdorff space and $F$ a compact, connected, locally contractible Hausdorff space.
Let $q \colon E \to X$ be a foliated bundle with fiber $F$, that is, a bundle whose structure group is reduced to the homeomorphism group $\Homeo(F)^{\delta}$ with the discrete topology.
Hirsch--Thurston \cite{MR370615} proved that the pullback $q^* \colon \HHH^*(X;\RR) \to \HHH^*(E;\RR)$ is injective if $\pi_1(X)$ is amenable.
Since the pullback of the Euler class of an oriented sphere bundle to the total space is zero, the following holds.
\begin{theorem}[{Corollary of \cite[Main Theorem]{MR370615}}]\label{thm:cor_HS}
  Let $X$ be a paracompact Hausdorff space and $q \colon E \to X$ be a foliated oriented $S^{2n-1}$-bundle. 
  If $\pi_1(X)$ is amenable, then the real Euler class $e(E) \in \HHH^{2n}(X;\RR)$ of $E$ is zero.
\end{theorem}

For the case of the foliated oriented circle bundle, this vanishing can be explained in terms of the bounded cohomology.
By Gromov's reformulation (\cite{Gr82}) of the Milnor--Wood inequality (\cite{Mi58},\cite{Wo71}), the universal Euler class $e \in \HHH^2(B\Homeo_+(S^1)^{\delta};\RR)$ is bounded, that is, contained in the image of the comparison map 
\[
  c\colon \HHH_b^2(B\Homeo_+(S^1)^{\delta};\RR) \to \HHH^2(B\Homeo_+(S^1)^{\delta};\RR),
\]
where $\HHH_b^*$ denotes the bounded cohomology.
Since the bounded cohomology $\HHH_b^{n}(X;\RR)$ is zero for $n \geq 1$ if $\pi_1(X)$ is amenable, the boundedness of the Euler class provides an alternative proof of Theorem \ref{thm:cor_HS} for foliated oriented circle bundles.

This argument cannot be applied to the Euler class for foliated oriented sphere bundles.
In fact, Monod--Nariman \cite{MR4588567} proved that the universal Euler class $e \in \HHH^4(B\Homeo_+(S^3)^{\delta};\RR)$ is unbounded.
More strongly, they proved that the bounded cohomology $\HHH_b^4(B\Homeo_+(S^3)^{\delta};\RR)$ is trivial.
Later, the unboundedness of the universal Euler class $e \in \HHH^{2n}(B\Homeo_+(S^{2n-1})^{\delta};\RR)$ for $n \geq 3$ was obtained in \cite{Zhou}.
Hence, for foliated oriented sphere bundles, we cannot use the boundedness to explain Theorem \ref{thm:cor_HS}.
In this context, Nariman proposed the following question.
\begin{question}[{\cite[Question 3.15]{2503.18274}}]\label{question}
  How can one explain this phenomenon that the Euler class in $\HHH^{2n}(B\Homeo_+(S^{2n-1})^{\delta};\RR)$ is unbounded but it vanishes on $BG^{\delta}$ for amenable subgroups $G$?
  Is it a ``hyperbolic'' class in the sense of Gromov? 
\end{question}

The notion of \emph{hyperbolic} cohomology classes was introduced by Gromov \cite{MR1085144}, where such classes were originally called \emph{$\tdbdd$-classes}. 
The hyperbolicity ensures the vanishing of the pullback of the classes to compact manifolds with amenable fundamental groups (see Subsection \ref{subsec:hyperbolicity} for the definition and properties).
Note that the bounded classes are hyperbolic.

There is a notion intermediate between boundedness and hyperbolicity; namely, weak boundedness.
The notion of weakly bounded classes was introduced in \cite{MR1432040} for degree $2$ group cohomology classes and in \cite{MR4648083} for any degree.
The weakly bounded classes of topological spaces are defined analogously (see Subsection \ref{subsec:linfty_hyp}).
For a topological space $X$, the inclusions
\[
  \{ \text{bounded classes} \} \subset \{ \text{weakly bounded classes} \} \subset \{ \text{hyperbolic classes} \} \subset \HHH^j(X;\RR)
\]
hold for $j \geq 1$ (Propositions \ref{prop:linfty_hyp_implies_hyp} and \ref{prop:bdd_wb}).

On a path-connected topological space $X$ with amenable $\pi_1(X)$, every weakly bounded class is zero (Proposition \ref{prop:weak_bdd_amenable}).
Moreover, the weak boundedness is natural with respect to continuous maps (Corollary \ref{cor:linfty_natural} and Definition \ref{def:weak_bdd_top}).
Hence the weak boundedness may explain the phenomenon in Question \ref{question}.

In this paper, we prove the following, which answers the question of Nariman.
\begin{theorem}\label{thm:main_l_infty}
  The universal Euler class $e \in \HHH^{2n}(B\Homeo_+(S^{2n-1})^{\delta};\RR)$ is weakly bounded.
  In particular, the universal Euler class $e$ is hyperbolic.
\end{theorem}

Weakly bounded classes that are not bounded were constructed in \cite{MR4648083} and \cite{MR4743508}.
By Theorem \ref{thm:main_l_infty}, the universal Euler class for $n \geq 2$ provides a natural example of a class that is weakly bounded but not bounded.


For foliated oriented smooth sphere bundles, the Pontryagin classes are defined as the topological Pontryagin classes of the cone of the sphere bundle (see Subsection \ref{subsec:def_Pont} for the definition).
In particular, the universal Pontryagin classes $p_i \in \HHH^{4i}(B\Diff_+(S^n)^{\delta};\RR)$ are defined.
Nariman \cite{MR5123834} proved that the universal Pontryagin classes $p_i \in \HHH^{4i}(B\Diff_+(S^{2m-1})^{\delta};\RR)$ are nonzero for $1 \leq i \leq m-1$.
Together with \cite[Theorem 1.8]{MR4588567} and \cite{Zhou}, we obtain the unboundedness of these universal Pontryagin classes.

For the universal Pontryagin classes, we prove the following.
\begin{theorem}\label{thm:main_pont}
  For every $n$ and $i$, the universal Pontryagin class $p_i \in \HHH^{4i}(B\Diff_+(S^n)^{\delta};\RR)$ is weakly bounded.
  In particular, the universal Pontryagin class $p_i$ is hyperbolic.
\end{theorem}

In \cite{MR5123834}, Nariman mentioned that there is an obstacle to extending the techniques of the proof of the non-vanishing of the Pontryagin classes to the volume-preserving case.
The proof of Theorem \ref{thm:main_pont}, combined with an averaging argument, yields the following, which shows that this obstacle is essential: the Pontryagin classes indeed vanish in the volume-preserving case.

\begin{theorem}\label{thm:pont_vol_vanish}
  Let $\Diff_{\vol}(S^n)$ be the group of volume-preserving diffeomorphisms of $S^n$.
  Then the universal Pontryagin classes $p_i \in \HHH^{4i}(B\Diff_{\vol}(S^n)^{\delta};\RR)$ are zero.
\end{theorem}

As a corollary to Theorem \ref{thm:main_pont}, we also obtain the following.
\begin{corollary}\label{cor:Pont_amenable}
  Let $q \colon E \to X$ be a foliated oriented smooth sphere bundle over a path-connected paracompact Hausdorff space $X$. 
  If $\pi_1(X)$ is amenable, then the Pontryagin classes $p_i(E)$ are zero.
\end{corollary}
Here a smooth sphere bundle means a sphere bundle over a topological space whose structure group is reduced to the diffeomorphism group of the sphere.

Since we use a Bott connection in the proof, the argument does not seem to be applicable to the universal Pontryagin classes on $B\Homeo_+(S^n)^{\delta}$.
It would be interesting to investigate the weak boundedness and the hyperbolicity of them.

This paper is organized as follows.
In Section \ref{sec:prel}, we recall the definitions and properties of hyperbolicity and weak boundedness of cohomology classes of topological spaces.
In Section \ref{sec:eu_po}, we recall the definitions and properties of the Euler class and the Pontryagin classes.
In Section \ref{sec:hyp_Cinfty}, we prove the hyperbolicity of the Euler class and Pontryagin classes in the $C^{\infty}$-category, which nicely explains the idea of the proof of Theorems \ref{thm:main_l_infty} and \ref{thm:main_pont}.
In Section \ref{sec:linfty_hyp_eu}, we prove Theorem \ref{thm:main_l_infty}, by applying the argument in Section \ref{sec:hyp_Cinfty} to the universal bundle over $B\Homeo_+(S^{2n-1})^{\delta}$.
In Section \ref{sec:linfty_hyp_po}, we prove Theorem \ref{thm:main_pont}, by applying the argument in Section \ref{sec:hyp_Cinfty} to the simplicial model of the universal bundle over $B\Diff_+(S^n)^{\delta}$.

\section*{Acknowledgement}
The author would like to thank Sam Nariman for several helpful discussions and suggestions on this project. 
Theorem \ref{thm:hyp_Cinfty} (2) was obtained during the author's visit to him at Purdue University, and the author is grateful for the warm hospitality.

The author is partially supported by JSPS KAKENHI Grant Number JP23K12971 and Research Fellowship Promoting International Collaboration, The Mathematical Society of Japan.

\section*{Use of AI}
The contents of Sections \ref{sec:linfty_hyp_eu} and \ref{sec:linfty_hyp_po} were developed with the assistance of Claude Opus 5.5 (Anthropic) through iterated discussions.
All mathematical arguments were independently verified by the author.
The manuscript was written by the author, with Claude used only for English language editing.
The author takes full responsibility for this paper.

\section{Hyperbolicity and weak boundedness}\label{sec:prel}

\subsection{Hyperbolicity}\label{subsec:hyperbolicity}
In this subsection, we recall the notion of hyperbolic cohomology classes introduced by Gromov \cite{MR1085144}.
First we define the hyperbolicity of cohomology classes on a compact connected manifold $M$.
For a Riemannian metric $h$ on $M$, define the norm $\| \cdot \|_{h}$ on the space $\Omega^{j}(M)$ of differential $j$-forms on $M$ by 
\[
  \| \alpha \|_{h} = \sup \{ \alpha_x(u_1, \ldots, u_{j}) \colon x \in M, u_i \in T_x M, h(u_i, u_i) = 1 \}.
\]
For the universal covering $\pi \colon \tM \to M$, let $\th$ denote the metric on $\tM$ induced by $h$.

\begin{definition}[{\cite{MR1085144}}]\label{def:hyp}
  Let $M$ be a compact connected manifold.
  \begin{enumerate}
    \item A differential form $\omega \in \Omega^j(M)$ is said to be \emph{$\tdbdd$} if the pullback $\pi^*\omega$ admits a bounded primitive, that is, there exists $\eta \in \Omega^{j-1}(\tM)$ such that $\pi^*\omega = d\eta$ and $\| \eta \|_{\th} < \infty$.
    \item A de Rham cohomology class $c \in \HHH_{\dr}^j(M;\RR)$ is said to be \emph{hyperbolic} if $c$ admits a $\tdbdd$ representative. 
  \end{enumerate}
\end{definition}
Note that the $\tdbdd$ness and the hyperbolicity do not depend on the choice of the Riemannian metric $h$ since $M$ is compact.
Moreover, since the exact forms are $\tdbdd$, every representative of a hyperbolic class is $\tdbdd$.

The hyperbolicity can be interpreted in terms of the $\ell^{\infty}$-de Rham cohomology.
To explain it, first we briefly recall the definition of $\ell^{\infty}$-de Rham cohomology (see \cite{MR5051790} for more details).
Let $M$ be a compact connected manifold and $\pi \colon \tM \to M$ the universal covering.
Let $h$ be a Riemannian metric on $M$ and $\th$ the metric on $\tM$ induced by $h$.
We set 
\[
  \Omega_{(\infty)}^j(\tM) = \{ \alpha \in \Omega^j(\tM) \colon \| \alpha \|_{\th} < \infty, \| d\alpha \|_{\th} < \infty \}.
\]
Then $(\Omega_{(\infty)}^*(\tM),d)$ gives rise to a subcomplex of $(\Omega^*(\tM),d)$.
The \emph{$\ell^{\infty}$-de Rham cohomology} $\HHH_{\dr(\infty)}^*(M;\RR)$ is the homology of the subcomplex $(\Omega_{(\infty)}^*(\tM),d)$.

By the compactness of $M$, the pullback $\pi^* \colon \Omega^*(M) \to \Omega^*(\tM)$ factors through $\Omega_{(\infty)}^*(\tM)$, and hence induces the map $\pi^* \colon \HHH_{\dr}^*(M;\RR) \to \HHH_{\dr(\infty)}^*(M;\RR)$.
By the definition of the hyperbolic class, we obtain the following.
\begin{lemma}\label{lem:linfty_coh_van_dr}
  Let $M$ be a compact connected manifold.
  A de Rham cohomology class $c \in \HHH_{\dr}^j(M;\RR)$ is hyperbolic if and only if $c$ is contained in the kernel of $\pi^* \colon \HHH_{\dr}^*(M;\RR) \to \HHH_{\dr(\infty)}^*(M;\RR)$.
\end{lemma}

As noted in the Introduction, the following holds.

\begin{theorem}[{\cite[Theorem 3.2]{MR4696270},\cite[Theorem 5.5]{MR3726716}}]\label{thm:amenable_vanish}
  Let $M$ be a compact connected manifold.
  If $\pi_1(M)$ is amenable, then all hyperbolic classes on $M$ are zero.
\end{theorem}

Notice that the pullback of a hyperbolic class to a compact connected manifold by a smooth map is again hyperbolic.
Since a continuous map between manifolds is homotopic to a smooth map by the Whitney approximation theorem, the hyperbolicity is preserved by pullback by continuous maps\footnote{Here we identify the de Rham cohomology classes with the singular cohomology classes under the de Rham isomorphism.} from compact connected manifolds.
From this, we define the hyperbolicity of a cohomology class on a topological space as follows.
\begin{definition}\label{def:top_hyperbolicity}
  Let $Z$ be a topological space.
  A singular cohomology class $c \in \HHH^j(Z;\RR)$ is said to be \emph{hyperbolic} if for every compact connected manifold $M$ and for every continuous map $f \colon M \to Z$, the pullback $f^*c \in \HHH^j(M;\RR)$ is hyperbolic.
\end{definition}
Note that Definition \ref{def:top_hyperbolicity} is equivalent to Definition \ref{def:hyp} for compact connected manifolds.

By Theorem \ref{thm:amenable_vanish} and Definition \ref{def:top_hyperbolicity}, if $c$ is a hyperbolic class on a topological space $Z$, then the pullback of $c$ to a $\pi_1$-amenable compact connected manifold is zero.

\subsection{Weak boundedness}\label{subsec:linfty_hyp}
The weak boundedness of group cohomology classes is defined in \cite{MR1432040} in degree $2$ and in \cite{MR4648083} in any degree.
In \cite[Proposition 1.11]{MR4648083}, the weak boundedness of a group cohomology class $c$ is characterized by the property that the class vanishes in the $\ell^{\infty}$-cohomology.
In this subsection, we introduce the weak boundedness of cohomology classes of topological spaces, using the vanishing in $\ell^{\infty}$-cohomology as the defining property.

For a topological space $X$, let $S_j(X)$ and $C_j(X)$ denote the spaces of singular simplices and singular chains on $X$, respectively.
Let $C^j(X;\RR)$ denote the space of singular cochains on $X$ with coefficients in $\RR$.

Let $\pi \colon \tX \to X$ be the universal covering of $X$.
For a singular simplex $\sigma \in S_j(\tX)$ and for $g \in \pi_1(X)$, define $\sigma^g \in S_j(\tX)$ by $\sigma^g(t) = \sigma(t) \cdot g$, where $\cdot g$ denotes the deck transformation by $g$.

We define the weak boundedness of cohomology classes on $X$ as follows.
\begin{definition}\label{def:linfty_hyp}
  Let $X$ be a topological space admitting the universal covering $\pi \colon \tX \to X$.
  \begin{enumerate}
    \item A singular cochain $v \in C^j(\tX;\RR)$ is said to be \emph{bounded on orbits} if for every singular simplex $\sigma \in S_j(\tX)$, the set $\{ v(\sigma^g) \colon g \in \pi_1(X) \}$ is bounded. 
    \item A cohomology class $c \in \HHH^j(X;\RR)$ is said to be \emph{weakly bounded} if there exists a singular cocycle $u \in C^j(X;\RR)$ representing $c$ and a singular cochain $v \in C^{j-1}(\tX;\RR)$ which is bounded on orbits such that $\pi^*u = \delta v$.
  \end{enumerate}
\end{definition}

The terminology of \emph{bounded on orbits} was introduced in \cite[Definition 2.4]{MR5051790}.

The definition of the weak boundedness above is equivalent to the vanishing in the $\ell^{\infty}$-cohomology of $X$.
To see this, let us recall the definition of the $\ell^{\infty}$-cohomology.
For the universal covering $\pi \colon \tX \to X$ of a topological space $X$, define a subcomplex $(C_{(\infty)}^*(\tX;\RR);\delta)$ of the singular cochain complex $(C^*(\tX;\RR),\delta)$ by
\begin{align}\label{ali:linfty_cochain}
  C_{(\infty)}^j(\tX;\RR) = \{ u \in C^j(\tX;\RR) \colon \text{bounded on orbits} \}.
\end{align}
The homology of this subcomplex $(C_{(\infty)}^*(\tX;\RR);\delta)$ is canonically isomorphic to the $\ell^{\infty}$-cohomology $\HHH_{(\infty)}^*(X;\RR)$ (\cite[Proposition 2.6]{MR5051790}). 

Since the pullback $\pi^* \colon C^*(X;\RR) \to C^*(\tX;\RR)$ factors through $C_{(\infty)}^*(\tX;\RR)$, we obtain the induced map $\pi^* \colon \HHH^*(X;\RR) \to \HHH_{(\infty)}^*(X;\RR)$.
By the definition of weak boundedness, we obtain the following.
\begin{lemma}\label{lem:linfty_coh_van}
  Let $X$ be a topological space admitting the universal covering.
  A cohomology class $c \in \HHH^j(X;\RR)$ is weakly bounded if and only if $c$ is contained in the kernel of $\pi^* \colon \HHH^*(X;\RR) \to \HHH_{(\infty)}^*(X;\RR)$.
\end{lemma}

\begin{remark}\label{rem:linfty_hyp_cellular}
  For a connected CW complex $X$, the cellular analogue of weak boundedness (resp. $C_{(\infty)}^*(X;\RR)$) is defined verbatim as in Definition \ref{def:linfty_hyp} (resp. in \eqref{ali:linfty_cochain}), with the singular cochains replaced by the cellular cochains.
  Then Lemma \ref{lem:linfty_coh_van} also holds.
  Since the cellular analogue of $\HHH_{(\infty)}^*(X;\RR)$ is canonically isomorphic to $\HHH_{(\infty)}^*(X;\RR)$ (\cite[Section 2]{MR5051790}), the cellular analogue of the weak boundedness is equivalent to the weak boundedness in singular cohomology.
\end{remark}

Lemma \ref{lem:linfty_coh_van} implies the following naturality of weak boundedness.

\begin{corollary}\label{cor:linfty_natural}
  Let $X$ and $Y$ be topological spaces admitting universal coverings, and $f \colon Y \to X$ a continuous map.
  If $c \in \HHH^*(X;\RR)$ is weakly bounded, then $f^*c \in \HHH^*(Y;\RR)$ is also weakly bounded.
\end{corollary}

\begin{proof}
  Let $\pi_X \colon \tX \to X$ and $\pi_Y \colon \widetilde{Y} \to Y$ be the universal coverings.
  Let $F \colon \widetilde{Y} \to \tX$ be a lift of $f \colon Y \to X$.
  Since $F$ is compatible with the deck transformations, $F$ induces a map $F^* \colon C_{(\infty)}^*(\tX;\RR) \to C_{(\infty)}^*(\widetilde{Y};\RR)$.
  Then we obtain the commutative diagram 
  \[
  \xymatrix{
    \HHH^*(X;\RR) \ar[r]^-{\pi_X^*} \ar[d]_-{f^*} & \HHH_{(\infty)}^*(X;\RR) \ar[d]^-{F^*} \\
    \HHH^*(Y;\RR) \ar[r]_-{\pi_Y^*} & \HHH_{(\infty)}^*(Y;\RR).
  }
  \]
  This, together with Lemma \ref{lem:linfty_coh_van}, implies the corollary.
\end{proof}

As in the case of the hyperbolic classes, the weakly bounded classes also vanish on $\pi_1$-amenable spaces.

\begin{lemma}\label{lem:linfty_hyp_amenable}
  Let $X$ be a topological space admitting the universal covering.
  If $\pi_1(X)$ is amenable, then all weakly bounded classes on $X$ are zero.
\end{lemma}

\begin{proof}
  By Lemma \ref{lem:linfty_coh_van}, it suffices to show that the map $\pi^*\colon \HHH^j(X;\RR) \to \HHH_{(\infty)}^j(X;\RR)$ is injective.
  For a cochain $v \in C_{(\infty)}^j(\tX;\RR)$ and a singular simplex $\widetilde{\sigma} \in S_j(\tX)$, define $v_{\widetilde{\sigma}} \colon \pi_1(X) \to \RR$ by 
  \[
    v_{\widetilde{\sigma}}(g) = v(\widetilde{\sigma}^g).
  \]
  Then $v_{\widetilde{\sigma}}$ is contained in $\ell^{\infty}(\pi_1(X))$ by the definition of $C_{(\infty)}^j(\tX;\RR)$.
  Take a left-invariant mean $\mu \colon \ell^{\infty}(\pi_1(X)) \to \RR$, and define a chain map $q \colon C_{(\infty)}^j(\tX;\RR) \to C^j(X;\RR)$ by 
  \[
    q(v)(\sigma) = \mu(v_{\widetilde{\sigma}}),
  \]
  where $\sigma \in S_j(X)$ is a singular simplex on $X$ and $\widetilde{\sigma} \in S_j(\tX)$ is a lift of $\sigma$.
  Note that $q$ is independent of the choice of the lift $\widetilde{\sigma}$.
  Then the composite of $\pi^* \colon C^j(X;\RR) \to C_{(\infty)}^j(\tX;\RR)$ and $q\colon C_{(\infty)}^j(\tX;\RR) \to C^j(X;\RR)$ is the identity, which implies the injectivity of $\pi^*\colon \HHH^j(X;\RR) \to \HHH_{(\infty)}^j(X;\RR)$.
\end{proof}

Following Definition \ref{def:top_hyperbolicity}, we define the weak boundedness for cohomology classes of arbitrary topological spaces as follows.
\begin{definition}\label{def:weak_bdd_top}
  Let $Z$ be a topological space.
  A cohomology class $c \in \HHH^j(Z;\RR)$ is said to be \emph{weakly bounded} if for every topological space $X$ admitting the universal covering and every continuous map $f \colon X \to Z$, the pullback $f^*c \in \HHH^j(X;\RR)$ is weakly bounded.
\end{definition}
Note that Definition \ref{def:weak_bdd_top} is equivalent to Definition \ref{def:linfty_hyp} for topological spaces admitting universal coverings by Corollary \ref{cor:linfty_natural}.

\begin{proposition}\label{prop:weak_bdd_amenable}
  Let $Z$ be a path-connected topological space.
  If $\pi_1(Z)$ is amenable, then all weakly bounded classes on $Z$ are zero.
\end{proposition}

\begin{proof}
  Let $c \in \HHH^j(Z;\RR)$ be weakly bounded.
  For a CW approximation $f \colon Y \to Z$, the pullback $f^*c \in \HHH^j(Y;\RR)$ is weakly bounded by Definition \ref{def:weak_bdd_top}.
  Note that the maps $f_* \colon \pi_1(Y) \to \pi_1(Z)$ and $f^* \colon \HHH^j(Z;\RR) \to \HHH^j(Y;\RR)$ are isomorphisms as $f$ is a weak homotopy equivalence.
  Since $\pi_1(Y) \cong \pi_1(Z)$ is amenable and the CW complex $Y$ admits the universal covering, the pullback $f^*c$ is zero by Lemma \ref{lem:linfty_hyp_amenable}.
  This implies that $c=0$.
\end{proof}

The weak boundedness implies the hyperbolicity as follows.

\begin{proposition}\label{prop:linfty_hyp_implies_hyp}
  Every weakly bounded class on a topological space $Z$ is hyperbolic.
\end{proposition}

\begin{proof}
  Let $c \in \HHH^j(Z;\RR)$ be a weakly bounded class.
  Let $M$ be a compact connected manifold and $f \colon M \to Z$ a continuous map.
  Then $f^*c \in \HHH^j(M;\RR)$ is weakly bounded by Definition \ref{def:weak_bdd_top}.
  By \cite[Theorem A.3]{MR5051790} and its proof, we have the following commutative diagram
  \[
  \xymatrix{
    \HHH_{\dr}^*(M;\RR) \ar[r]^-{\pi^*} \ar[d]_-{\cong} & \HHH_{\dr(\infty)}^*(M;\RR) \ar[d]^-{\cong} \\
    \HHH^*(M;\RR) \ar[r]_-{\pi^*} & \HHH_{(\infty)}^*(M;\RR),
  }
  \]
  where the vertical maps are the de Rham isomorphisms.
  This commutative diagram, together with Lemmas \ref{lem:linfty_coh_van_dr} and \ref{lem:linfty_coh_van}, implies the proposition.
\end{proof}

Recall that a class $c\in \HHH^j(Z;\mathbb{R})$ is \emph{bounded} if it is represented by a bounded singular cocycle. 
The boundedness implies the weak boundedness in positive degrees as follows.

\begin{proposition}\label{prop:bdd_wb}
Let $Z$ be a topological space and $j\geq 1$. 
Then every bounded class $c\in \HHH^j(Z;\mathbb{R})$ is weakly bounded.
\end{proposition}

\begin{proof}
Note that the pullback of a bounded class by a continuous map is bounded. 
By Definition \ref{def:weak_bdd_top}, it suffices to show the proposition for a topological space $X$ admitting the universal covering $\pi \colon \tX \to X$. 
Let $u\in C^j(X;\RR)$ be a bounded cocycle representing $c$.
Then $\pi^*u$ is a bounded cocycle on $\tX$. 
Since $\tX$ is simply connected, its bounded cohomology vanishes in positive degrees (\cite{Gr82}; see also \cite{Fr}). 
Hence there exists a bounded cochain $v\in C^{j-1}(\tX;\RR)$ such that $\pi^*u=\delta v$. 
Since $v$ is bounded, it is bounded on orbits, and hence $c$ is weakly bounded.
\end{proof}

\section{The Euler class and the Pontryagin classes}\label{sec:eu_po}
In this section, we recall the definitions and properties of the Euler class and the Pontryagin classes of oriented sphere bundles.

\subsection{The Euler class}\label{subsec:def_Euler}
Let $D^{n}$ be a closed ball whose boundary is $S^{n-1}$.
Let $q\colon E\to X$ be an oriented $S^{n-1}$-bundle, and let $\bq\colon \bE \to X$ be the $D^n$-bundle obtained by taking the fiberwise closed cone of $E$. 
The Thom class $U \in H^{n}(\bE,E;\mathbb Z)$ is the unique class whose restriction to each fiber $(D^{n},S^{n-1})$ is the generator of $\HHH^{n}(D^{n},S^{n-1})$.
The \emph{Euler class} $e(E) \in H^{n}(X;\ZZ)$ is defined as the pullback of the Thom class $U$ under $X \xrightarrow{s} \bE \hookrightarrow (\bE,E)$, where $s$ is the zero section (see \cite[Section 4.D]{MR1867354}).
Note that $q^*e(E)=0$ in $H^n(E;\ZZ)$ by the exactness of the Gysin sequence $H^0(X;\ZZ)\xrightarrow{\smile e(E)}H^n(X;\ZZ)\xrightarrow{q^*}H^n(E;\ZZ)$.

Applying the above construction to the universal foliated oriented sphere bundle
\[
  q \colon E\Homeo_+(S^{n-1})^{\delta} \times_{\Homeo_+(S^{n-1})^{\delta}} S^{n-1} \to B\Homeo_+(S^{n-1})^{\delta},
\]
we obtain the \emph{universal Euler class} $e \in \HHH^n(B\Homeo_+(S^{n-1})^{\delta};\ZZ)$.

By abuse of notation, we use the symbol $e(E)$ and $e$ to denote the \emph{real} Euler class, that is, the image of $e(E)$ and $e$ under the change of coefficients homomorphism $\HHH^{n}(X;\ZZ) \to \HHH^n(X;\RR)$ and $\HHH^{n}(B\Homeo_+(S^{n-1})^{\delta};\ZZ) \to \HHH^n(B\Homeo_+(S^{n-1})^{\delta};\RR)$.
Since the (integral) Euler class for even-dimensional sphere bundles is $2$-torsion, the real Euler class is considered only for odd-dimensional sphere bundles.

\subsection{The Pontryagin class}\label{subsec:def_Pont}
For a Euclidean bundle $E \to X$, there are topological Pontryagin classes $p_i(E) \in \HHH^{4i}(X;\QQ)$, which are defined rationally (see \cite{MR4372633}, \cite{MR4635347} and the references therein).
For a sphere bundle $q \colon E \to X$, let $C(q) \colon C(E) \to X$ be the open cone of $E$, that is, the Euclidean bundle obtained by taking the fiberwise open cone of $E$.
The \emph{$i$-th Pontryagin class} $p_i(E) \in \HHH^{4i}(X;\QQ)$ is defined as the $i$-th topological Pontryagin class $p_i(C(E))$ of the open cone $C(E)$ of $E$.
Note that the topological Pontryagin classes for a vector bundle (regarded as a Euclidean bundle) coincide with the Pontryagin classes for the vector bundle.

Applying the above construction to the universal foliated oriented smooth sphere bundle
\[
  q \colon E\Diff_+(S^n)^{\delta} \times_{\Diff_+(S^n)^{\delta}} S^n \to B\Diff_+(S^n)^{\delta},
\]
we obtain the \emph{universal Pontryagin classes} $p_i \in \HHH^{4i}(B\Diff_+(S^n)^{\delta};\QQ)$.

As in the case of the Euler class, we use the symbol $p_i(E)$ to denote the \emph{real} Pontryagin class by abuse of notation.

The open cone of a sphere bundle and the vertical tangent bundle are related as follows.
\begin{lemma}[{\cite[Lemma 4.1]{MR5123834}}]\label{lem:cone_vertical_tangent_bundle}
  Let $q \colon E \to M$ be an oriented smooth $S^{n}$-bundle over a compact manifold $M$ and let $C(q) \colon C(E) \to M$ be the open cone of $E$. 
  Let $T^vE$ be the vertical tangent bundle of the fiber bundle $q \colon E \to M$ and let $\epsilon^1$ be the trivial $\RR$-bundle over $E$. 
  Then there is an isomorphism of topological bundles
  \[
    T^vE \oplus \epsilon^1 \cong q^*(C(E)),
  \]
  as topological $\RR^{n+1}$-bundles.
  In particular, the equality $p_i(T^vE) = q^*p_i(E)$ holds.
\end{lemma}

By this lemma, we obtain the following.
\begin{corollary}\label{cor:Pontryagin_vertical_univ}
  Set $E_{\univ} = E\Diff_+(S^n)^{\delta} \times_{\Diff_+(S^n)^{\delta}} S^n$ and let $q \colon E_{\univ} \to B\Diff_+(S^n)^{\delta}$ be the universal bundle.
  Let $T^vE_{\univ} \to E_{\univ}$ be the vertical tangent bundle of $q \colon E_{\univ} \to B\Diff_+(S^n)^{\delta}$.
  Then the pullback $q^*p_i$ of the universal $i$-th Pontryagin class coincides with the $i$-th Pontryagin class $p_i(T^vE_{\univ})$ of the vertical tangent bundle $T^vE_{\univ} \to E_{\univ}$.
\end{corollary}

\begin{proof}
  We set $c = q^*p_i - p_i(T^v E_{\univ}) \in \HHH^{4i}(E_{\univ};\RR)$, and we will prove that $c=0$.
  By the universal coefficient theorem, the cohomology $\HHH^{4i}(E_{\univ};\RR)$ is isomorphic to $\Hom(\HHH_{4i}(E_{\univ};\ZZ),\RR)$.
  For every homology class $h \in \HHH_{4i}(E_{\univ};\ZZ)$, there exist a positive integer $k$, a closed oriented manifold $M$, and a continuous map $f \colon M \to E_{\univ}$ such that 
  \[
    f_*[M] = kh \in \HHH_{4i}(E_{\univ};\ZZ)
  \]
  holds by Thom's realization theorem (\cite{MR61823}).
  Hence, to prove $c = 0$, it suffices to show that $f^*c = 0$ for every such $f$.

  Set $E = f^*q^*E_{\univ}$, and consider the following commutative diagram of pullback bundles
  \begin{align}\label{ali:comm_diag_pullback}
  \xymatrix{
    E \ar[r]^-{F} \ar[d]_-{q_E} & q^*E_{\univ} \ar[r]^-{\pr_2} \ar[d] & E_{\univ} \ar[d]^-q \\
    M \ar[r]^-f & E_{\univ} \ar[r]^-q & B\Diff_+(S^n)^{\delta}.
  }  
  \end{align}
  Recall that the pullback bundles $q^*E_{\univ}$ and $E = f^*q^*E_{\univ}$ are given as 
  \begin{align*}
    &q^*E_{\univ} = \{ (y,z) \in E_{\univ} \times E_{\univ} \colon q(y) = q(z) \}\\
    &E = f^*q^*E_{\univ} = \{ (x,(y,z)) \in M \times q^*E_{\univ} \colon f(x) = y \},
  \end{align*}
  and the maps $\pr_2$ and $F$ in the diagram are given by $\pr_2(y,z) = z$ and $F(x,(y,z)) = (y,z)$.
  Define sections $s \colon E_{\univ} \to q^*E_{\univ}$ and $\sigma \colon M \to f^*q^*E_{\univ}$ by 
  \[
    s(y) = (y,y), \ \ \sigma(x) = (x,(f(x),f(x))).
  \]
  Then $F\circ \sigma = s\circ f$ holds.
  Moreover, $\pr_2 \circ s = \id \colon E_{\univ} \to E_{\univ}$.
  Hence we obtain the following commutative diagram
  \begin{align}\label{ali:comm_diag_section}
  \xymatrix{
    E \ar[r]^-{F} & q^*E_{\univ} \ar[r]^-{\pr_2} & E_{\univ} \ar[d]^-q \\
    M \ar[r]_-f \ar[u]^-{\sigma} & E_{\univ} \ar[r]_-q \ar[u]^-{s} \ar[ur]^-{\id} & B\Diff_+(S^n)^{\delta}.
  }  
  \end{align}
  By the commutativity of diagram \eqref{ali:comm_diag_section}, the pullback $f^*c$ coincides with $\sigma^*F^*\pr_2^*c$.
  Since $F^*\pr_2^*(T^vE_{\univ}) = T^v(E)$, we have 
  \[
    F^*\pr_2^*p_i(T^vE_{\univ}) = p_i(T^vE).
  \]
  Moreover, by the commutativity of diagram \eqref{ali:comm_diag_pullback}, we obtain 
  \[
    F^*\pr_2^*q^*p_i = q_E^*f^*q^*p_i = q_E^*(p_i(E)).
  \]
  Applying Lemma \ref{lem:cone_vertical_tangent_bundle} to the bundle $q_E \colon E \to M$, we obtain 
  \[
    F^*\pr_2^*c = q_E^*(p_i(E)) - p_i(T^vE) = 0.
  \]
  Hence $f^*c = \sigma^*F^*\pr_2^*c = 0$.
\end{proof}

\section{Hyperbolicity in $C^{\infty}$-category}\label{sec:hyp_Cinfty}

In this section, we prove the following.
\begin{theorem}\label{thm:hyp_Cinfty}
  \begin{enumerate}[$(1)$]
    \item The universal Euler class $e \in \HHH^{2n}(B\Diff_+(S^{2n-1})^{\delta};\RR)$ is hyperbolic.
    \item The universal Pontryagin classes $p_i \in \HHH^{4i}(B\Diff_+(S^n)^{\delta};\RR)$ are hyperbolic.
  \end{enumerate}  
\end{theorem}

Theorem \ref{thm:hyp_Cinfty} (1) and (2) can be deduced from Theorems \ref{thm:main_l_infty} and \ref{thm:main_pont}, respectively.
However, we include their independent proofs because they illustrate the key ideas of the proof of Theorems \ref{thm:main_l_infty} and \ref{thm:main_pont} in a simpler setting.

Throughout this section, for a manifold $M$ we use the symbol $\HHH^*(M;\RR)$ to denote the de Rham cohomology by abuse of notation.

\subsection{Leafwise cohomology}\label{subsec:lw_coh}
For a foliated manifold $(E,\FFF)$, we set 
\[
  \III(\FFF) = \{ \alpha \in \Omega^*(E) \colon i_L^*\alpha = 0 \text{ for every leaf } L \},
\]
where $i_L \colon L \to E$ is the inclusion.
This is a subcomplex of the de Rham complex $(\Omega^*(E), d)$, and hence the quotient $\Omega^*(\FFF) = \Omega^*(E)/\III(\FFF)$ gives rise to the cochain complex $(\Omega^*(\FFF), d_{\FFF})$.
The \emph{leafwise cohomology} $\HHH^*(\FFF)$ is the homology of the complex $(\Omega^*(\FFF), d_{\FFF})$.
The short exact sequence $0 \to \III(\FFF) \to \Omega^*(E) \xrightarrow{r} \Omega^*(E)/\III(\FFF) \to 0$ of complexes induces a cohomology long exact sequence 
\begin{align}\label{eq:ex_seq_lw_coh}
  \cdots \to \HHH^j(\III^*(\FFF)) \to \HHH^j(E;\RR) \xrightarrow{r_*} \HHH^j(\FFF) \to \HHH^{j+1}(\III^*(\FFF)) \to \cdots.
\end{align}

Let $(E,g)$ be a Riemannian manifold.
For $\alpha \in \Omega^j(\FFF)$, the norm $\| \alpha \|_g$ is defined by 
\[
  \| \alpha \|_g := \sup \{ \widetilde{\alpha}_y(v_1, \ldots, v_j) \colon y \in E, v_i \in T_y\FFF, g(v_i, v_i) = 1 \},
\]
where $\widetilde{\alpha}$ is an arbitrary element of $\Omega^*(E)$ satisfying $r(\widetilde{\alpha}) = \alpha$.
The value $\widetilde{\alpha}_y(v_1, \ldots, v_j)$ does not depend on the choice of $\widetilde{\alpha}$ by the definition of $\III(\FFF)$.

\subsection{Criterion of hyperbolicity}

In this subsection, we prove the following criterion of the hyperbolicity.
\begin{theorem}\label{thm:condition}
  Let $M$ be a connected manifold and $q \colon E \to M$ a foliated smooth fiber bundle, and $\FFF$ the foliation on $E$.
  Assume that $E$ is compact.
  Then a cohomology class $c \in \HHH^j(M;\RR)$ satisfying $r_* \circ q^*(c) = 0 \in \HHH^j(\FFF)$ is hyperbolic.
\end{theorem}

Let $q \colon E \to M$ be a foliated smooth fiber bundle with fiber $F$ as above.
Let $\pi \colon \tM \to M$ be the universal covering.
By using the holonomy homomorphism $\rho \colon \pi_1(M) \to \Diff(F)$ for $\FFF$, we regard the foliated bundle $q \colon E \to M$ as the suspension bundle $q \colon \tM \times_{\rho} F \to M$.
For a base point $x \in F$, define a map $\varphi_x \colon \tM \to \tM \times_{\rho} F \cong E$ by 
\[
  \varphi_x(z) = [z,x].
\]
This fits into the following commutative diagram
\[
\xymatrix{
  \tM \ar[r]^-{\varphi_x} \ar[d]_-{\pi} & \tM \times_{\rho} F \cong E \ar[d]^-{q} \\
  M \ar@{=}[r] & M.
}
\]

Let $h$ be a Riemannian metric on $M$ and $\th$ the metric on $\tM$ induced by $h$ and $\pi$.
Define a metric $g_{\FFF}$ on $T\FFF$ by 
\[
  g_{\FFF}(v,w) = h(Dq(v),Dq(w)),
\]
and extend it to a Riemannian metric $g$ on $E$ by using the decomposition $TE = T\FFF \oplus T^vE$.

\begin{lemma}\label{lem:key_ref}
  Let $h$ and $g$ be as above.
  Assume that $E$ is compact.
  Then for every $\alpha \in \Omega^j(E)$, the inequalities
  \[
    \| \varphi_x^*\alpha \|_{\th} \leq \| r(\alpha) \|_{g} < \infty
  \]
  hold.
\end{lemma}

\begin{proof}
  Since $\varphi_x(\tM)$ is a leaf of $\FFF$, the derivative $D \varphi_x \colon T\tM \to TE$ factors through $T\FFF$.
  By the definition of $g$, we have
  \[
    g(D\varphi_x(u), D\varphi_x(u)) = g_{\FFF}(D\varphi_x(u), D\varphi_x(u)) = h(D\pi(u), D\pi(u)) = \th(u,u).
  \]
  Hence we obtain 
  \begin{align*}
    \| \varphi_x^* \alpha \|_{\th} &= \sup \{ \varphi_x^*\alpha_z(u_1, \ldots, u_{j}) \colon z \in \tM, u_i \in T_z \tM, \th(u_i, u_i) = 1 \} \\
    &= \sup \{ \alpha_{\varphi_x(z)}(D\varphi_x(u_1), \ldots, D\varphi_x(u_{j})) \colon z \in \tM, u_i \in T_z \tM, \th(u_i, u_i) = 1 \}\\
    &\leq \sup \{ \alpha_y (v_1, \ldots, v_j) \colon y \in E, v_i \in T_y\FFF, g(v_i,v_i) = 1 \} = \| r(\alpha) \|_{g}.
  \end{align*}
  The inequality $\| r(\alpha) \|_{g} < \infty$ follows from the compactness of $E$.
\end{proof}

\begin{proof}[Proof of Theorem \ref{thm:condition}]
  Let $c$ be an element of $\HHH^j(M;\RR)$ satisfying $r_* \circ q^*(c) = 0$.
  Take a representative $\omega \in \Omega^j(M)$ of $c$.
  By the condition $r_* \circ q^*(c) = 0$, we can take $\alpha \in \Omega^{j-1}(E)$ and $\beta \in \Omega^j(E) \cap \III(\FFF)$ such that $q^* \omega = \beta + d\alpha$.
  Since $\beta$ is an element of $\III(\FFF)$ and $\varphi_x(\tM)$ is a leaf of $\FFF$, the pullback $\varphi_x^* \beta$ is zero.
  Hence we obtain 
  \[
    \pi^* \omega = \varphi_x^* q^* \omega = \varphi_x^*(\beta + d\alpha) = d\varphi_x^*\alpha.
  \]
  Since $\varphi_x^*\alpha$ is bounded by Lemma \ref{lem:key_ref}, the representative $\omega$ is $\tdbdd$.
\end{proof}

\subsection{Proof of Theorem \ref{thm:hyp_Cinfty}}

Let $q \colon E \to M$ be a foliated oriented smooth sphere bundle over a compact connected manifold $M$.
In this subsection, we prove Theorem \ref{thm:hyp_Cinfty}; the hyperbolicity of the Euler class and the Pontryagin classes for $E$.

\begin{proof}[Proof of Theorem \ref{thm:hyp_Cinfty} (1)]
  As noted in Subsection \ref{subsec:def_Euler}, the Euler class $e(E) \in \HHH^{2n}(M;\RR)$ satisfies $q^* e(E) = 0$, and hence the condition of Theorem \ref{thm:condition}.
  Together with the naturality of the Euler class and Definition \ref{def:top_hyperbolicity}, we obtain the hyperbolicity of the universal Euler class $e \in \HHH^{2n}(B\Diff_+(S^{2n-1})^{\delta};\RR)$.
\end{proof}

\begin{proof}[Proof of Theorem \ref{thm:hyp_Cinfty} (2)]
  Let $p_i(E) \in \HHH^{4i}(M;\RR)$ be the $i$-th Pontryagin class of $E$.
  By Lemma \ref{lem:cone_vertical_tangent_bundle}, the pullback $q^*p_i(E)$ coincides with $p_i(T^vE)$.
  Note that the vertical tangent bundle $T^vE$ for $q \colon E \to M$ is identified with the normal bundle for the foliation $\FFF$ on $E$.
  Take a Bott connection $\nabla$ on $T^vE$.
  Then the Pontryagin class $p_i(T^vE)$ is represented by $P_i(\Omega)$, where $P_i$ is the $i$-th Pontryagin polynomial and $P_i(\Omega)$ is the element of $\Omega^{4i}(E)$ obtained by gluing the pairing $P_i(\Omega^{U})$ of $P_i$ and the curvature matrix $\Omega^U$ of $\nabla$ on the local trivialization of $T^vE$.
  Since $\Omega^U$ is the curvature of the Bott connection, the form $P_i(\Omega)$ is contained in $\Omega^{4i}(E) \cap \III(\FFF)$.
  This implies that the Pontryagin class $q^* p_i(E) = p_i(T^vE)$ is contained in the image of the map $\HHH^{4i}(\III^*(\FFF)) \to \HHH^{4i}(E;\RR)$.
  By the exactness of \eqref{eq:ex_seq_lw_coh}, we obtain $r_* \circ q^*p_i(E) = 0$.
  Hence $p_i(E)$ is hyperbolic by Theorem \ref{thm:condition}.
  Together with the naturality of the Pontryagin class and Definition \ref{def:top_hyperbolicity}, this yields the hyperbolicity of the universal Pontryagin class $p_i \in \HHH^{4i}(B\Diff_+(S^n)^{\delta};\RR)$.
\end{proof}

\section{Proof of Theorem \ref{thm:main_l_infty}}\label{sec:linfty_hyp_eu}
Let $F$ be a compact manifold and $G$ a subgroup of $\Homeo(F)$.
We apply the argument for the hyperbolicity in the $C^{\infty}$-category to the universal bundle 
\[
  q \colon EG^{\delta}\times_{G^{\delta}} F \to BG^{\delta}.
\]

The key ingredient of the proof is a theorem of Frigerio \cite{MR2765720} about the continuous cohomology.
To state his theorem, let us recall the definition of the continuous cohomology.
Let $X$ be a topological space and $S_j(X)$ the space of singular $j$-simplices, endowed with the compact-open topology.
Let $C^j(X;\RR)$ be the space of singular $j$-cochains with coefficients in $\RR$.
A singular $j$-cochain $u \in C^j(X;\RR)$ is called a \emph{continuous cochain} if 
\[
  u|_{S_j(X)} \colon S_j(X) \to \RR
\] 
is continuous. 
Let $C_c^j(X;\RR)$ be the space of continuous $j$-cochains on $X$.
Then $(C_c^*(X;\RR),\delta)$ gives rise to a subcomplex of the singular cochain complex $(C^*(X;\RR),\delta)$, and the homology $\HHH_c^*(X;\RR)$ of $(C_c^*(X;\RR),\delta)$ is called the \emph{continuous cohomology} of $X$.
Here the inclusion $i \colon C_c^*(X;\RR) \to C^*(X;\RR)$ induces a map $i^* \colon \HHH_c^*(X;\RR) \to \HHH^*(X;\RR)$.

\begin{theorem}[{\cite[Theorem 1.1]{MR2765720}}]\label{thm:frigerio}
  Suppose $X$ has the homotopy type of a metrizable and locally contractible topological space.
  Then the map $i^*\colon \HHH_c^*(X;\RR) \to \HHH^*(X;\RR)$ is an isomorphism.
\end{theorem}

We can apply Theorem \ref{thm:frigerio} to $BG^{\delta}$ and $EG^{\delta} \times_{G^{\delta}} F$.
Indeed, since $BG^{\delta}$ and $F$ have the homotopy type of CW complexes, so does the fiber bundle $EG^{\delta} \times_{G^{\delta}} F$ by \cite[Proposition (0)]{MR154286}.
It is well-known that every CW complex has the homotopy type of an ANR (\cite[Theorem 2]{MR100267}; see also \cite[CW-ANR theorem]{Warner05}), and every ANR is metrizable and locally contractible.
Hence $BG^{\delta}$ and $EG^{\delta} \times_{G^{\delta}} F$ satisfy the assumption of Theorem \ref{thm:frigerio}.

\begin{proposition}\label{prop:family_of_cochains}
  Let $c \in \HHH^j(BG^{\delta};\RR)$ be a cohomology class satisfying $q^* c = 0$.
  Then there exist a representative $u \in C^j(BG^{\delta};\RR)$ of $c$ and a family $\{ v_x \}_{x \in F}$ of singular $(j-1)$-cochains of $EG^{\delta}$ such that 
  \begin{enumerate}[$(1)$]
    \item $\delta v_x = \pi^*u$ for every $x \in F$,
    \item for every $\sigma \in S_{j-1}(EG^{\delta})$, the map $F \to \RR; x \mapsto v_x(\sigma)$ is continuous, and 
    \item $v_x(\sigma^g) = v_{g(x)}(\sigma)$ for every $x \in F$ and $g \in G$.
  \end{enumerate}
\end{proposition}

\begin{proof}
  By Theorem \ref{thm:frigerio} applied to $BG^{\delta}$, take a continuous cocycle $u \in C_c^j(BG^{\delta};\RR)$ representing $c$.
  By the assumption $q^*c=0$ and Theorem \ref{thm:frigerio} applied to $EG^{\delta} \times_{G^{\delta}} F$, we take a continuous cochain $v \in C_c^{j-1}(EG^{\delta}\times_{G^{\delta}}F;\RR)$ such that $\delta v = q^*u$.

  For an element $x \in F$, define a map $\varphi_x \colon EG^{\delta} \to EG^{\delta} \times_{G^{\delta}}F$ by 
  \[
    \varphi_x(z) = [z,x].
  \]
  Then this gives a commutative diagram 
  \[
  \xymatrix{
    EG^{\delta} \ar[r]^-{\varphi_x} \ar[d]_-{\pi} & EG^{\delta} \times_{G^{\delta}} F \ar[d]^-{q} \\
    BG^{\delta} \ar@{=}[r] & BG^{\delta}.
  }
  \]
  Set $v_x = \varphi_x^* v$.
  We will verify that $u$ and $\{ v_x \}_{x \in F}$ are desired ones.
  
  By the commutativity of the diagram, we have 
  \[
    \pi^*u = \varphi_x^*q^*u = \delta \varphi_x^*v = \delta v_x.
  \]
  Hence $(1)$ holds.

  Next we prove $(2)$.
  Fix a singular simplex $\sigma \in S_{j-1}(EG^{\delta})$.
  Since the map 
  \[
    F \times \Delta^{j-1} \to EG^{\delta} \times_{G^{\delta}} F\ ;\ \  (a,t) \mapsto [\sigma(t),a]
  \]
  is continuous, the map $\Phi_{\sigma} \colon F \to S_{j-1}(EG^{\delta}\times_{G^{\delta}}F)$ sending $x \in F$ to $(\varphi_x)_*\sigma$ is continuous.
  Since $v$ is a continuous cochain, the composition $v \circ \Phi_{\sigma} \colon F \to \RR$ is continuous.
  This shows $(2)$.

  $(3)$ follows from the equality $(\varphi_x)_*\sigma^g = (\varphi_{g(x)})_*\sigma$.
\end{proof}

For the universal bundle $q \colon EG^{\delta} \times_{G^{\delta}} F \to BG^{\delta}$, the following weaker analogue of Theorem \ref{thm:condition} holds.

\begin{theorem}\label{thm:condition_linfty}
  If a cohomology class $c \in \HHH^j(BG^{\delta};\RR)$ satisfies $q^* c = 0$, then $c$ is weakly bounded.
\end{theorem}

\begin{proof}
  Take $u$ and $\{v_x \}_{x \in F}$ as in Proposition \ref{prop:family_of_cochains}.
  Since $\pi \colon EG^{\delta} \to BG^{\delta}$ is the universal covering and $v_x$ satisfies $\delta v_x = \pi^* u$ by (1) in Proposition \ref{prop:family_of_cochains}, it suffices to show that $v_x$ is bounded on orbits.
  By (3) in Proposition \ref{prop:family_of_cochains}, we have 
  \[
    \{ v_x(\sigma^g) \colon g \in G \} = \{ v_{g(x)}(\sigma) \colon g \in G \} \subset \{ v_y(\sigma) \colon y \in F \}.
  \]
  By (2) in Proposition \ref{prop:family_of_cochains} and the compactness of $F$, the space $\{ v_y(\sigma) \colon y \in F \}$ is compact, and hence bounded.
\end{proof}

\begin{proof}[Proof of Theorem \ref{thm:main_l_infty}]
  For $G = \Homeo_+(S^{2n-1})$, recall that the universal Euler class $e \in \HHH^{2n}(BG^{\delta};\RR)$ satisfies $q^*e = 0$, where $q \colon EG^{\delta}\times_{G^{\delta}}S^{2n-1} \to BG^{\delta}$.
  Hence Theorem \ref{thm:condition_linfty} implies the weak boundedness of $e$.

  The hyperbolicity of $e$ follows from Proposition \ref{prop:linfty_hyp_implies_hyp}.
\end{proof}

\section{Proof of Theorem \ref{thm:main_pont}}\label{sec:linfty_hyp_po}

\subsection{Simplicial manifold and simplicial de Rham theory}
In this subsection we briefly recall the simplicial manifolds and the simplicial de Rham theory, which will be used in the proof of Theorem \ref{thm:main_pont}.
See \cite{D} for more details.

A \emph{simplicial manifold} $X_{\bullet}$ is a family of manifolds $\{ X_n \}_{n \geq 0}$ with smooth face maps and degeneracy maps
\[
  \epsilon_i \colon X_n \to X_{n-1} \text{ and } \eta_i \colon X_n \to X_{n+1}
\]
for $0 \leq i \leq n$, satisfying the following relations:
\begin{align*}
  \epsilon_i \epsilon_j &= \epsilon_{j-1} \epsilon_i \ \  \text{ for } i < j, \\
  \eta_i \eta_j &= \eta_{j+1} \eta_i \ \  \text{ for } i \leq j, \\
  \epsilon_i\eta_j &= \begin{cases}
    \eta_{j-1}\epsilon_i  & \text{ for } i<j, \\
    \id & \text{ for } i = j, j+1, \\
    \eta_j\epsilon_{i-1} & \text{ for } i > j+1.
  \end{cases}
\end{align*}
The \emph{fat realization} $\| X_{\bullet} \|$ is the quotient space
\[
  \| X_{\bullet} \| = \coprod_{n \geq 0} \Delta^n \times X_n /\sim,
\]
where the identification is given by $(\epsilon^i(t),x) \sim (t,\epsilon_i(x))$ for $t \in \Delta^{n}$ and $x\in X_{n+1}$.
Here $\Delta^n$ is the standard $n$-simplex given by 
\[
  \Delta^n = \{ (t_0, \ldots, t_n) \in \RR^{n+1} \colon \sum_{i=0}^{n} t_i = 1, t_i \geq 0 \text{ for each } i \}
\]
and the map $\epsilon^i \colon \Delta^n \to \Delta^{n+1}$ is given by 
\[
  \epsilon^i(t_0, \ldots, t_n) = (t_0, \ldots, t_{i-1}, 0, t_i, \ldots, t_n).
\]

Let $X_{\bullet}$ and $Y_{\bullet}$ be simplicial manifolds.
A \emph{simplicial map} $f_{\bullet} \colon X_{\bullet} \to Y_{\bullet}$ is a family $f_{\bullet} = \{ f_n \colon X_n \to Y_n \}_{n \geq 0}$ of smooth maps that are compatible with the face maps.
A simplicial map naturally induces a continuous map $\|f_{\bullet} \| \colon \| X_{\bullet} \| \to \| Y_{\bullet} \|$ between the fat realizations.

For a simplicial manifold $X_{\bullet}$, there are two kinds of de Rham complexes; $A^*(X_{\bullet})$ and $\AAA^*(X_{\bullet})$.
For an integer $m \geq 0$, a simplicial $m$-form $\lambda$ on $X_{\bullet}$ is a family $\lambda = \{ \lambda_n \}_{n \geq 0}$ of $m$-forms $\lambda_n \in \Omega^m(\Delta^n \times X_n)$ satisfying
\[
  (\epsilon^i \times \id)^* \lambda_n = (\id \times \epsilon_i)^* \lambda_{n-1} \in \Omega^m(\Delta^{n-1} \times X_n)
\]
for every $n \geq 1$ and $0 \leq i \leq n$.
Let $A^m(X_{\bullet})$ be the set of the simplicial $m$-forms on $X_{\bullet}$.
The exterior derivative $d \colon \Omega^m(\Delta^n \times X_n) \to \Omega^{m+1}(\Delta^n \times X_n)$ induces a differential $d \colon A^m(X_{\bullet}) \to A^{m+1}(X_{\bullet})$, which gives a cochain complex $(A^*(X_{\bullet}),d)$.

For non-negative integers $k,l$ such that $k+l = m$, let $A^{k,l}(X_{\bullet})$ be the set of simplicial $m$-forms $\lambda = \{ \lambda_n \}_{n \geq 0}$ that have degree $l$ in the $X_n$-variables for every $n$.
Then $A^m(X_{\bullet})$ is decomposed as $\bigoplus_{0 \leq k \leq m} A^{k,m-k}(X_{\bullet})$.

The other de Rham complex $\AAA^*(X_{\bullet})$ is given as follows.
For non-negative integers $k,l$, we set 
\[
  \AAA^{k,l}(X_{\bullet}) = \Omega^l(X_k),
\]
and define the horizontal differential $\delta \colon \AAA^{k,l}(X_{\bullet}) \to \AAA^{k+1,l}(X_{\bullet})$ by 
\[
  \delta = \sum_{i=0}^{k+1}(-1)^i\epsilon_i^*.
\]
The vertical differential $\mathbf{d} \colon \AAA^{k,l}(X_{\bullet}) \to \AAA^{k,l+1}(X_{\bullet})$ is given as $(-1)^k d \colon \Omega^l(X_k) \to \Omega^{l+1}(X_k)$.
Then $(\AAA^{*,*}, \delta, \mathbf{d})$ gives rise to a double complex, and $\AAA^*(X_{\bullet})$ is defined as the total complex of it.

\begin{theorem}[\cite{MR413122}]\label{thm:simplcial_deRham}
  There are isomorphisms 
  \[
    \HHH^*(A^*(X_{\bullet})) \cong \HHH^*(\AAA^*(X_{\bullet})) \cong \HHH^*(\| X_{\bullet} \|;\RR).
  \]
\end{theorem}
The isomorphism $\HHH^*(A^*(X_{\bullet})) \to \HHH^*(\AAA^*(X_{\bullet}))$ is given as follows.
For an element $\lambda_{\bullet} = \{ \lambda_n \}_{n \geq 0}$ of $A^{k,l}(X_{\bullet})$, define $I_{\Delta}(\lambda_{\bullet}) \in \AAA^{k,l}(X_{\bullet})$ by 
\[
  I_{\Delta}(\lambda_{\bullet}) = \int_{\Delta^k} \lambda_k \in \Omega^l(X_k) = \AAA^{k,l}(X_{\bullet}).
\]
This induces a cochain map $I_{\Delta} \colon A^*(X_{\bullet}) \to \AAA^*(X_{\bullet})$, which gives the isomorphism above.

Note that for a simplicial map $f_{\bullet} \colon X_{\bullet} \to Y_{\bullet}$, the pullback maps 
\[
  f_{\bullet}^* \colon A^*(Y_{\bullet}) \to A^*(X_{\bullet}), \ \ f_{\bullet}^* \colon \AAA^*(Y_{\bullet}) \to \AAA^*(X_{\bullet})
\]
are defined naturally, and induce the pullback maps between cohomology groups.
Moreover, the map $I_{\Delta}$ is compatible with the pullback maps.

\begin{remark}\label{rem:discrete_simp_cellular}
If each component $X_n$ of the simplicial manifold $X_{\bullet}$ is discrete, then $A^k(X_{\bullet}) = A^{k,0}(X_{\bullet})$ and
\begin{align*}
  \AAA^{k,l}(X_{\bullet}) = \begin{cases}
    0 & l \geq 1, \\
    \mathrm{Map}(X_k,\RR) & l = 0.
  \end{cases}
\end{align*}
Since the set of $n$-cells of the fat realization $\| X_{\bullet} \| = \coprod_{n \geq 0} \Delta^n \times X_n / \sim$ is bijective to $X_n$, the cochain group $\AAA^{k,0}(X_{\bullet}) = \mathrm{Map}(X_k,\RR)$ coincides with the cellular cochain group $C_{\CW}^k(\| X_{\bullet} \|)$ of the fat realization $\| X_{\bullet} \|$.
Moreover, by the definition of $\delta \colon \AAA^{k,0}(X_{\bullet}) \to \AAA^{k+1,0}(X_{\bullet})$, the cochain complex $\AAA^*(X_{\bullet})$ coincides with the cellular cochain complex $C_{\CW}^*(\| X_{\bullet} \|)$.
Furthermore, for $\omega_{\bullet} \in A^{k}(X_{\bullet}) = A^{k,0}(X_{\bullet})$, the element $I_{\Delta}(\omega_{\bullet})$ as an element of $C_{\CW}^k(\| X_{\bullet} \|;\RR)$ is described as 
\begin{align}\label{ali:derham_isom_discrete}
  I_{\Delta}(\omega_{\bullet})(\sigma) = \int_{\Delta^k}\iota_{\sigma}^*\omega_k,
\end{align}
where $\sigma \in X_k = S_{k}^{\CW}(\| X_{\bullet} \|)$ is a $k$-cell on $\| X_{\bullet} \|$, and $\iota_{\sigma} \colon \Delta^k \to \Delta^k \times X_k$ is the map defined by $\iota_{\sigma}(t) = (t,\sigma)$.
\end{remark}

\subsection{Simplicial models of classifying spaces and universal bundles}
For a manifold $F$ and a subgroup $G$ of $\Diff(F)$, we introduce four simplicial manifolds $EG_{\bullet}^{\delta}$, $BG_{\bullet}^{\delta}$, $FG_{\bullet}^{\delta}$, and $TFG_{\bullet}^{\delta}$ as follows.
The simplicial manifold $EG_{\bullet}^{\delta} = \{ EG_n^{\delta} \}_{n \geq 0}$ is defined by $EG_n^{\delta} = (G^{\delta})^{n+1}$ with the face map
$\epsilon_i \colon EG_n^{\delta} \to EG_{n-1}^{\delta}$ and the degeneracy map $\eta_i \colon EG_n^{\delta} \to EG_{n+1}^{\delta}$ of the form
\begin{align*}
  &\epsilon_i(g_0, \ldots, g_n) = (g_0, \ldots, g_{i-1}, g_{i+1}, \ldots, g_n), \\
  &\eta_i(g_0, \ldots, g_n) = (g_0, \ldots, g_{i-1}, g_i, g_i, g_{i+1}, \ldots, g_n).
\end{align*}
Here $EG_n^{\delta}$ is regarded as a $0$-dimensional manifold.

Define the right $G$-action on $EG_n^{\delta}$ by 
\[
  (g_0, \ldots, g_n)^g = (g_0g, \ldots, g_ng).
\]
Then the simplicial manifold $BG_{\bullet}^{\delta}$ is defined as the quotient $BG_n^{\delta} = EG_n^{\delta}/G$, with the face and degeneracy maps induced by those of $EG_{\bullet}^{\delta}$.

Define a right $G$-action on $(G^{\delta})^{n+1}\times F$ and $(G^{\delta})^{n+1} \times TF$ by 
\[
  (g_0, \ldots, g_n; x)^g = (g_0g, \ldots, g_ng; g^{-1}(x))
\]
and
\[
  (g_0, \ldots, g_n; v)^g = (g_0g, \ldots, g_ng; dg^{-1}(v)),
\]
respectively.
Then the simplicial manifolds $FG_{\bullet}^{\delta}$ and $TFG_{\bullet}^{\delta}$ are defined by 
\[
  FG_{n}^{\delta} = ((G^{\delta})^{n+1}\times F)/G, \ \ TFG_{n}^{\delta} = ((G^{\delta})^{n+1}\times TF)/G
\]
with the face and degeneracy maps of the form 
\begin{align*}
  &\epsilon_i([g_0, \ldots, g_n;x]) = [g_0, \ldots, g_{i-1}, g_{i+1}, \ldots, g_n; x] \\
  &\eta_i([g_0, \ldots, g_n;x]) = [g_0, \ldots, g_{i-1}, g_i, g_i, g_{i+1}, \ldots, g_n; x]
\end{align*}
for $[g_0, \ldots, g_n;x] \in FG_{n}^{\delta}$, and 
\begin{align*}
  &\epsilon_i([g_0, \ldots, g_n;v]) = [g_0, \ldots, g_{i-1}, g_{i+1}, \ldots, g_n; v] \\
  &\eta_i([g_0, \ldots, g_n;v]) = [g_0, \ldots, g_{i-1}, g_i, g_i, g_{i+1}, \ldots, g_n; v]
\end{align*}
for $[g_0, \ldots, g_n;v] \in TFG_n^{\delta}$.

It is known that the fat realizations $\|EG_{\bullet}^{\delta}\|$, $\| BG_{\bullet}^{\delta} \|$, $\|FG_{\bullet}^{\delta}\|$, and $\|TFG_{\bullet}^{\delta}\|$ provide models for $EG^{\delta}$, $BG^{\delta}$, $EG^{\delta}\times_{G^{\delta}}F$, and $EG^{\delta} \times_{G^{\delta}}TF$, respectively (see \cite{D} and \cite{MR505649}).
In particular, there is the following commutative diagram of simplicial maps
\begin{align}\label{ali:comm_diag_simp_manifolds}
\xymatrix{
   & TFG_{\bullet}^{\delta} \ar[d]^-{\tau_{\bullet}} & & & EG^{\delta} \times_{G^{\delta}} TF \ar[d]^-{\tau} \\
   EG_{\bullet}^{\delta} \ar[r]^-{(\varphi_x)_{\bullet}} \ar[d]_-{\pi_{\bullet}} & FG_{\bullet}^{\delta} \ar[d]^-{q_{\bullet}} & \xrightarrow{\text{fat realization}} & EG^{\delta} \ar[r]^-{\varphi_x} \ar[d]_-{\pi} & EG^{\delta} \times_{G^{\delta}} F \ar[d]^-{q} \\
   BG_{\bullet}^{\delta} \ar@{=}[r] & BG_{\bullet}^{\delta} & & BG^{\delta} \ar@{=}[r] & BG^{\delta}.
}  
\end{align}
Here $\pi_{\bullet}, q_{\bullet}$, and $\tau_{\bullet}$ are induced by the natural projections.
The simplicial map $(\varphi_x)_{\bullet} = \{ (\varphi_x)_n \colon EG_n^{\delta} \to FG_n^{\delta} \}_{n \geq 0}$ is defined by 
\[
  (\varphi_x)_n(g_0, \ldots, g_n) = [g_0, \ldots, g_n;x]
\]
for each $x \in F$.
Taking the fat realizations, we obtain the commutative diagram of the right-hand side.
Note that the bundle $\tau \colon EG^{\delta} \times_{G^{\delta}} TF \to EG^{\delta}\times_{G^{\delta}} F$ is the vertical tangent bundle of $q \colon EG^{\delta}\times_{G^{\delta}} F \to BG^{\delta}$.

\subsection{Simplicial vector bundles and simplicial Bott connection}
Let $E_{\bullet}$ and $M_{\bullet}$ be simplicial manifolds.
A \emph{map} $f_{\bullet} \colon E_{\bullet} \to M_{\bullet}$ is a family $f_{\bullet} = \{ f_n \colon E_n \to M_n \}_{n \geq 0}$ of smooth maps which are compatible with the face maps.
A map $q_{\bullet} \colon E_{\bullet} \to M_{\bullet}$ is called a \emph{simplicial vector bundle} if each $q_n \colon E_n \to M_n$ is a vector bundle of the same rank and each face map $\epsilon_i \colon E_n \to E_{n-1}$ is a bundle map.
A \emph{simplicial connection} $\nabla_{\bullet}$ on a simplicial vector bundle $q_{\bullet} \colon E_{\bullet} \to M_{\bullet}$ is a family $\nabla_{\bullet} = \{ \nabla_n \}_{n \geq 0}$ of connections 
\[
  \nabla_n \colon \XXX(\Delta^n \times M_n) \times \GG(\Delta^n \times E_n) \to \GG(\Delta^n \times E_n)
\]
of the vector bundles $\Delta^n \times E_n \to \Delta^n \times M_n$ satisfying 
\begin{align}\label{ali:simp_conn_cond}
  (\id \times \epsilon_i)^* \nabla_{n-1} = (\epsilon^i \times \id)^* \nabla_n
\end{align}
for each $i$ and $n$.
Here $\XXX(\Delta^n \times M_n)$ and $\GG(\Delta^n \times E_n)$ denote the set of vector fields of $\Delta^n \times M_n$ and the set of sections of $\Delta^n \times E_n$, respectively.

Notice that the natural projection $q_n \colon TFG_{n}^{\delta} \to FG_{n}^{\delta}$ induces the simplicial vector bundle $q_{\bullet} \colon TFG_{\bullet}^{\delta} \to FG_{\bullet}^{\delta}$.
We now define a simplicial connection on this simplicial vector bundle.
For each $n$ and $0 \leq j \leq n$, we have a bundle map 
\[
\xymatrix{
  \Delta^n \times TFG_n^{\delta} \ar[r]^-{\tzeta_{n,j}} \ar[d] & TF \ar[d] \\
  \Delta^n \times FG_n^{\delta} \ar[r]^-{\zeta_{n,j}} & F,
}
\]
where the maps $\zeta_{n,j} \colon \Delta^n \times FG_n^{\delta} \to F$ and $\tzeta_{n,j} \colon \Delta^n \times TFG_n^{\delta} \to TF$ are defined by 
\begin{align*}
  &\zeta_{n,j}((t_0, \ldots, t_n), [g_0, \ldots, g_n;x]) = g_j(x), \\ 
  &\tzeta_{n,j}((t_0, \ldots, t_n), [g_0, \ldots, g_n;v]) = dg_j(v).
\end{align*}
Let $\nabla^F$ be a connection on $TF \to F$, and define a connection $\nabla_n$ on $q_n \colon \Delta^n \times TFG_{n}^{\delta} \to \Delta^n \times FG_{n}^{\delta}$ by setting 
\[
  \nabla_n = \sum_{j=0}^n t_j \cdot \zeta_{n,j}^*\nabla^F.
\]

\begin{lemma}
  The family $\nabla_{\bullet} = \{ \nabla_n \}_{n \geq 0}$ is a simplicial connection on $q_{\bullet} \colon TFG_{\bullet}^{\delta} \to FG_{\bullet}^{\delta}$.
\end{lemma}

\begin{proof}
  Notice that 
  \[
    \zeta_{n-1,j} \circ (\id \times \epsilon_i) = \begin{cases}
      \zeta_{n,j} \circ (\epsilon^i \times \id) & j \leq i-1\\
      \zeta_{n,j+1} \circ (\epsilon^i \times \id) & i \leq j.
    \end{cases}
  \]
  This implies that $(\id\times \epsilon_i)^*\nabla_{n-1} = (\epsilon^i \times \id)^*\nabla_n$.
\end{proof}

Each connection $\nabla_n$ on $\Delta^n \times TFG_n^{\delta} \to \Delta^n \times FG_n^{\delta}$ induces the Pontryagin form $P_i(\Omega_n) \in \Omega^{4i}(\Delta^n \times FG_n^{\delta})$, where $P_i$ is the $i$-th Pontryagin polynomial and $\Omega_n$ is the curvature of $\nabla_n$.
Since $\nabla_{\bullet}$ is a simplicial connection, that is, satisfies \eqref{ali:simp_conn_cond}, the family $P_i(\Omega_{\bullet}) = \{ P_i(\Omega_n) \}_{n \geq 0}$ is a simplicial $4i$-form.
By the Chern--Weil theory for simplicial bundles (\cite[Section 3]{MR413122}; see also \cite{D}), the $i$-th Pontryagin class of the bundle $EG^{\delta}\times_{G^{\delta}} TF \to EG^{\delta}\times_{G^{\delta}} F$ is given by 
\[
  [P_i(\Omega_{\bullet})] \in \HHH^*(A^*(FG_{\bullet}^{\delta})) \cong \HHH^*(EG^{\delta}\times_{G^{\delta}}F;\RR).
\]

Define a subcomplex $\III(FG_{\bullet}^{\delta})$ of $A^*(FG_{\bullet}^{\delta})$ by 
\begin{align}\label{ali:I_simplicial}
  \III(FG_{\bullet}^{\delta}) = \{ \lambda_{\bullet} = \{ \lambda_n \}_{n \geq 0} \in A^*(FG_{\bullet}^{\delta}) \colon i_{z}^*\lambda_n = 0 \text{ for every } z \in FG_n^{\delta} \},
\end{align}
where $i_z \colon \Delta^n \to \Delta^n \times FG_n^{\delta}$ is the map defined by $i_z(t) = (t,z)$.
Then, together with the quotient complex $Q(FG_{\bullet}^{\delta}) = A^*(FG_{\bullet}^{\delta})/\III(FG_{\bullet}^{\delta})$, we obtain the cohomology long exact sequence 
\[
  \to \HHH^j(\III(FG_{\bullet}^{\delta})) \to \HHH^j(A^*(FG_{\bullet}^{\delta})) \xrightarrow{r_*} \HHH^j(Q(FG_{\bullet}^{\delta})) \to \HHH^{j+1}(\III(FG_{\bullet}^{\delta})) \to, 
\]
where $r_* \colon \HHH^j(A^*(FG_{\bullet}^{\delta})) \to \HHH^j(Q(FG_{\bullet}^{\delta}))$ is the map induced by the quotient map $r \colon A^*(FG_{\bullet}^{\delta}) \to Q(FG_{\bullet}^{\delta})$.

\begin{lemma}\label{lem:simp_Bott_conn}
  The Pontryagin form $P_i(\Omega_{\bullet})$ is contained in $\III(FG_{\bullet}^{\delta})$.
  In particular, the Pontryagin class $p_i(EG^{\delta} \times_{G^{\delta}}TF)$ of the vector bundle $EG^{\delta} \times_{G^{\delta}}TF \to EG^{\delta} \times_{G^{\delta}}F$ is contained in the kernel of $r_* \colon \HHH^{4i}(A^*(FG_{\bullet}^{\delta})) \to \HHH^{4i}(Q(FG_{\bullet}^{\delta}))$.
\end{lemma}

\begin{proof}
  The composite $\zeta_{n,j} \circ i_z \colon \Delta^n \to F$ is a constant map for each $j$.
  Hence the pullback connection $i_z^* \nabla_n$ on $i_z^* TFG_n^{\delta} \to \Delta^n$ is the trivial connection, and hence the curvature is $0$.
  This implies that $i_z^*P_i(\Omega_n) = 0$.
\end{proof}

Thus the simplicial connection $\nabla_{\bullet}$ can be seen as a simplicial analogue of the Bott connection.

\subsection{Proof of Theorem \ref{thm:main_pont}}

In this subsection we complete the proof of Theorem \ref{thm:main_pont}.
First we provide a simplicial analogue of Proposition \ref{prop:family_of_cochains}.
Recall that $q \colon EG^{\delta}\times_{G^{\delta}}F \to BG^{\delta}$ (resp. $\pi \colon EG^{\delta} \to BG^{\delta}$) is the universal bundle (resp. the universal covering), which is obtained as the realization of the simplicial map $q_{\bullet} \colon FG_{\bullet}^{\delta} \to BG_{\bullet}^{\delta}$ of projections (resp. $\pi_{\bullet} \colon EG_{\bullet}^{\delta} \to BG_{\bullet}^{\delta}$).

\begin{proposition}\label{prop:simp_family_cochain}
  Let $F$ be a compact manifold and $G$ a subgroup of $\Diff(F)$.
  Let $c \in \HHH^j(BG^{\delta};\RR) \cong \HHH^j(A^*(BG_{\bullet}^{\delta}))$ be a cohomology class satisfying 
  \[
    r_* \circ q^* (c) = 0 \in \HHH^j(Q(FG_{\bullet}^{\delta})).
  \]
  Then there exist a representative $w \in C_{\CW}^j(BG^{\delta};\RR)$ of $c$ and a family $\{ a_x \}_{x \in F}$ of cellular $(j-1)$-cochains of $EG^{\delta}$ such that 
  \begin{enumerate}[$(1)$]
    \item $\delta a_x = \pi^*w$ for every $x \in F$,
    \item for every $\sigma \in S_{j-1}^{\CW}(EG^{\delta})$, the map $F \to \RR; x \mapsto a_x(\sigma)$ is continuous, and
    \item $a_x(\sigma^g) = a_{g(x)}(\sigma)$ for every $x \in F$ and $g \in G$.
  \end{enumerate}
\end{proposition}

\begin{proof}
  Recall from \eqref{ali:comm_diag_simp_manifolds} that we have the commutative diagram
  \[
  \xymatrix{
   EG_{\bullet}^{\delta} \ar[r]^-{(\varphi_x)_{\bullet}} \ar[d]_-{\pi_{\bullet}} & FG_{\bullet}^{\delta} \ar[d]^-{q_{\bullet}} \\
   BG_{\bullet}^{\delta} \ar@{=}[r] & BG_{\bullet}^{\delta}.
  }  
  \]
  Here the simplicial map $(\varphi_x)_{\bullet}$ is defined by 
  \[
    (\varphi_x)_n(g_0, \ldots, g_n) = [g_0, \ldots, g_n;x]
  \]
  for $x \in F$ and for $(g_0, \ldots, g_n) \in EG_n^{\delta}$.
  Let $\omega \in A^j(BG_{\bullet}^{\delta})$ be a representative of $c$.
  The assumption $r_*\circ q^*(c) = 0$ implies that there exist $\alpha_{\bullet} \in A^{j-1}(FG_{\bullet}^{\delta})$ and $\beta_{\bullet} \in \III(FG_{\bullet}^{\delta})$ such that 
  \[
    q_{\bullet}^* \omega_{\bullet} = \beta_{\bullet} + d \alpha_{\bullet}.
  \]
  Then we obtain 
  \[
    \pi_{\bullet}^* \omega_{\bullet} = (\varphi_x)_{\bullet}^* q_{\bullet}^* \omega_{\bullet} = (\varphi_x)_{\bullet}^*(\beta_{\bullet} + d \alpha_{\bullet}) = (\varphi_x)_{\bullet}^*\beta_{\bullet} + d((\varphi_x)_{\bullet}^*\alpha_{\bullet}).
  \]
  
  For $\mathbf{g} \in EG_n^{\delta}$, define $\iota_{\mathbf{g}} \colon \Delta^n \to \Delta^n \times EG_n^{\delta}$ by 
  \[
    \iota_{\mathbf{g}}(t) = (t,\mathbf{g}).
  \]
  Then we have the commutative diagram 
  \[
  \xymatrix{
    \Delta^n \ar[r]^-{i_{[\mathbf{g},x]}} \ar[rd]_-{\iota_{\mathbf{g}}} & \Delta^n\times FG_n^{\delta} \\
    & \Delta^n \times EG_n^{\delta} \ar[u]_-{\id \times (\varphi_x)_n},
  }
  \]
  where $i_{[\mathbf{g},x]}$ is the map in \eqref{ali:I_simplicial}.
  By the assumption that $\beta_{\bullet} \in \III(FG_{\bullet}^{\delta})$, the pullback $i_{[\mathbf{g},x]}^*\beta_n$ is zero for every $\mathbf{g} \in EG_n^{\delta}$.
  This, together with the fact that $EG_n^{\delta}$ is discrete, implies that the pullback $(\varphi_x)_{\bullet}^*\beta_{\bullet}$ is zero.
  Hence we obtain 
  \begin{align}\label{ali:condition1_simp}
    \pi_{\bullet}^*\omega_{\bullet} = d(\varphi_x)_{\bullet}^*\alpha_{\bullet}.
  \end{align}

  We set $w = I_{\Delta}(\omega_{\bullet})$ and $a_x = I_{\Delta}((\varphi_x)_{\bullet}^*\alpha_{\bullet})$.
  By Remark \ref{rem:discrete_simp_cellular}, we have $\AAA^m(BG_{\bullet}^{\delta}) = \AAA^{m,0}(BG_{\bullet}^{\delta}) = C_{\CW}^m(\|BG_{\bullet}^{\delta}\|;\RR)$ and $\AAA^m(EG_{\bullet}^{\delta}) = \AAA^{m,0}(EG_{\bullet}^{\delta}) = C_{\CW}^m(\|EG_{\bullet}^{\delta}\|;\RR)$. 
  Under these identifications, we regard $w$ and $a_x$ as the elements of $C_{\CW}^j(\| BG^{\delta} \|;\RR)$ and $C_{\CW}^{j-1}(\| EG^{\delta} \|;\RR)$, respectively.
  We will verify that $w$ and $\{ a_x \}_{x \in F}$ are desired ones.
 
  Since $I_{\Delta}$ is the natural chain map, the equality \eqref{ali:condition1_simp} implies $(1)$.

  Recall that the set of $(j-1)$-cells of $\| EG_{\bullet}^{\delta} \|$ is bijective to $EG_{j-1}^{\delta}$, and we identify them.
  For a $(j-1)$-cell $\mathbf{g} \in EG_{j-1}^{\delta}$ and for $g \in G$, we have
  \[
    a_x(\mathbf{g}^g) = I_{\Delta}((\varphi_x)_{\bullet}^*\alpha_{\bullet})(\mathbf{g}^g) = \int_{\Delta^{j-1}} \iota_{\mathbf{g}^g}^* (\id \times (\varphi_x)_{j-1})^*\alpha_{j-1} = \int_{\Delta^{j-1}} i_{[\mathbf{g}^g,x]}^* \alpha_{j-1},
  \]
  where the second equality is from \eqref{ali:derham_isom_discrete}.
  Decompose $\alpha_{j-1} \in \Omega^{j-1}(\Delta^{j-1} \times FG_{j-1}^{\delta})$ as 
  \[
    \alpha_{j-1} = \sum_{k=0}^{j-1} \alpha_{j-1}^{(k)},
  \]
  where $\alpha_{j-1}^{(k)}$ has degree $k$ in the $FG_{j-1}^{\delta}$-variables.
  Then 
  \[
    \int_{\Delta^{j-1}} i_{[\mathbf{g}^g,x]}^* \alpha_{j-1} = \int_{\Delta^{j-1}} i_{[\mathbf{g}^g,x]}^* \alpha_{j-1}^{(0)}.
  \]
  Set $\alpha_{j-1}^{(0)} = f \cdot dt_1 \wedge \cdots \wedge dt_{j-1}$, where $f \colon \Delta^{j-1}\times FG_{j-1}^{\delta} \to \RR$ is a smooth function.
  Then
  \begin{align*}
    \int_{\Delta^{j-1}} i_{[\mathbf{g}^g,x]}^* \alpha_{j-1}^{(0)} &= \int_{\Delta^{j-1}} f((t_0, \ldots, t_{j-1}),[\mathbf{g}^g,x])dt_1 \wedge \cdots \wedge dt_{j-1} \\
    &= \int_{\Delta^{j-1}} f((t_0, \ldots, t_{j-1}),[\mathbf{g},g(x)])dt_1 \wedge \cdots \wedge dt_{j-1}.
  \end{align*}
  Hence we obtain 
  \begin{align}\label{ali:a_x_conti}
    a_x(\mathbf{g}^g) = \int_{\Delta^{j-1}} f((t_0, \ldots, t_{j-1}),[\mathbf{g},g(x)])dt_1 \wedge \cdots \wedge dt_{j-1} = a_{g(x)}(\mathbf{g}),
  \end{align}
  the value of which is continuous with respect to $x \in F$.
  This implies $(2)$ and $(3)$.
\end{proof}

Proposition \ref{prop:simp_family_cochain} yields a simplicial analogue of Theorem \ref{thm:condition}; a criterion of the weak boundedness in terms of simplicial forms.

\begin{theorem}\label{thm:condition_simplicial_model}
  Let $F$ be a compact manifold and $G$ a subgroup of $\Diff(F)$.
  If a cohomology class $c \in \HHH^j(BG^{\delta};\RR) \cong \HHH^j(A^*(BG_{\bullet}^{\delta}))$ satisfies 
  \[
    r_* \circ q^* (c) = 0 \in \HHH^j(Q(FG_{\bullet}^{\delta})),
  \]
  then $c$ is weakly bounded.
\end{theorem}

\begin{proof}
  Let $w$ and $\{ a_x \}_{x \in F}$ be as in Proposition \ref{prop:simp_family_cochain}.
  Since $\pi\colon EG^{\delta} \to BG^{\delta}$ is the universal covering and $a_x$ satisfies $\delta a_x = \pi^*w$ by (1) in Proposition \ref{prop:simp_family_cochain}, it suffices to show that $a_x$ is bounded on orbits.
  By \eqref{ali:a_x_conti}, we have 
  \[
    \{ a_x(\mathbf{g}^g) \colon g \in G \} = \{ a_{g(x)}(\mathbf{g}) \colon g \in G \} \subset \{ a_y(\mathbf{g}) \colon y \in F \}.
  \]
  By (2) of Proposition \ref{prop:simp_family_cochain} and the compactness of $F$, the space $\{ a_y(\mathbf{g}) \colon y \in F \}$ is compact, and hence bounded.
\end{proof}

\begin{proof}[Proof of Theorem \ref{thm:main_pont}]
  Set $G = \Diff_+(S^n)$ and let $p_i \in \HHH^{4i}(BG^{\delta};\RR)$ be the $i$-th universal Pontryagin class.
  To prove the weak boundedness of $p_i$, it suffices to show that $r_*\circ q^*(p_i) = 0$ for the universal bundle $q \colon EG^{\delta} \times_{G^{\delta}} S^n \to BG^{\delta}$ by Theorem \ref{thm:condition_simplicial_model}.
  This follows from Corollary \ref{cor:Pontryagin_vertical_univ} and Lemma \ref{lem:simp_Bott_conn}. 

  The hyperbolicity of $p_i$ follows from Proposition \ref{prop:linfty_hyp_implies_hyp}.
\end{proof}

\begin{proof}[Proof of Corollary \ref{cor:Pont_amenable}]
  Set $G = \Diff_+(S^n)$ and let $f \colon X \to BG^{\delta}$ be the classifying map of $E$.
  Then $p_i(E) = f^*p_i$, which is weakly bounded by Theorem \ref{thm:main_pont} and Definition \ref{def:weak_bdd_top}.
  Hence the amenability of $\pi_1(X)$, together with Proposition \ref{prop:weak_bdd_amenable}, implies that $p_i(E) = 0$. 
\end{proof}

\subsection{Vanishing of the Pontryagin classes for groups of content-preserving diffeomorphisms}
In \cite{MR370615}, Hirsch--Thurston considered not only the amenable groups but also the case where the holonomy preserves a content on the fiber.
As a corollary, the Euler class on the group of content-preserving homeomorphisms is zero. 
In this subsection, we prove an analogous vanishing result for the Pontryagin classes.
As a corollary, we obtain Theorem \ref{thm:pont_vol_vanish}.

First we recall the notion of content.
A \emph{content} on a topological space $F$ is a linear functional $S$ on the vector space $C(F)$ of continuous real valued functions on $F$ such that $S(c) = c$ for all constant functions $c$.
A typical example of a content is a probability measure on the Borel sets.
If $F$ is an oriented manifold, then a normalized volume form is also an example of a content.

For a content $S$ on a manifold $F$ and a homeomorphism $g$ of $F$, define the pullback $g^*S$ by 
\[
  g^*S(\phi) = S(\phi \circ g)
\]
for $\phi \in C(F)$.
For a subgroup $G$ of $\Diff(F)$, we set
\[
  G_S = \{ g \in G \colon g^*S = S \}.
\]

The conditions in Proposition \ref{prop:simp_family_cochain} imply the vanishing of the cohomology class on $BG_S^{\delta}$ as follows.
\begin{proposition}\label{prop:pont_cont_pres_zero}
  Let $F$ be a compact manifold and $G$ a subgroup of $\Diff(F)$.
  Let $c \in \HHH^j(BG^{\delta};\RR)$ be a cohomology class.
  Assume that there exist a representative $w \in C_{\CW}^j(BG^{\delta};\RR)$ of $c$ and a family $\{ a_x \}_{x \in F}$ of cellular $(j-1)$-cochains of $EG^{\delta}$ such that 
  \begin{enumerate}[$(1)$]
    \item $\delta a_x = \pi^*w$ for every $x \in F$,
    \item for every $\sigma \in S_{j-1}^{\CW}(EG^{\delta})$, the map $F \to \RR; x \mapsto a_x(\sigma)$ is continuous, and
    \item $a_x(\sigma^g) = a_{g(x)}(\sigma)$ for every $x \in F$ and $g \in G$.
  \end{enumerate}
  Then, for every content $S$ on $F$, the pullback of the class $c$ to $BG_S^{\delta}$ is zero.
\end{proposition}

\begin{proof}
  By abuse of notation, let $w$ and $a_x$ denote the restriction of $w$ and $a_x$ to $BG_S^{\delta}$ and $EG_S^{\delta}$, respectively.
  For $\sigma\in S_{j-1}^{\CW}(EG_{S}^{\delta})$, define $\nu_{\sigma} \colon F \to \RR$ by
  \[
    \nu_{\sigma}(x) = a_x(\sigma),
  \]
  which is an element of $C(F)$ by the assumption (2).
  Define $\ba \in C_{\CW}^{j-1}(EG_{S}^{\delta};\RR)$ by
  \[
    \ba(\sigma) = S(\nu_{\sigma}).
  \]
  The assumption (1), together with the definition of content, implies that $\delta \ba = \pi^* w$.
  Moreover, by the definition of $G_S$ and the assumption (3), the cochain $\ba$ is $G_S$-invariant.
  Hence $\ba$ descends to a cochain on $BG_S^{\delta}$, which implies $c = [w] = 0$ on $BG_S^{\delta}$.
\end{proof}

\begin{theorem}\label{thm:pont_cont_zero}
  Let $S$ be a content on $S^n$ and $\Diff_{+,S}(S^n)$ the group of $S$-preserving and orientation-preserving diffeomorphisms of $S^n$.
  Then the pullbacks of the universal Pontryagin classes $p_i$ to $B\Diff_{+,S}(S^n)^{\delta}$ are zero.
\end{theorem}

\begin{proof}
  We have shown in the proof of Theorem \ref{thm:main_pont} that the universal Pontryagin class $p_i$ satisfies the assumption in Proposition \ref{prop:simp_family_cochain} for $G = \Diff_+(S^n)$.
  Hence $p_i$ satisfies the assumption in Proposition \ref{prop:pont_cont_pres_zero}.
  Since the group $G_S$ is $\Diff_{+,S}(S^n)$, we obtain Theorem \ref{thm:pont_cont_zero}.
\end{proof}

\begin{proof}[Proof of Theorem \ref{thm:pont_vol_vanish}]
  Applying Theorem \ref{thm:pont_cont_zero} to the content induced by the normalized volume form on $S^n$, we obtain Theorem \ref{thm:pont_vol_vanish}.
\end{proof}

\begin{remark}
  Let $S$ be a content on $S^{2n-1}$ and set 
  \[
    \Homeo_{+,S}(S^{2n-1}) = \{ g \in \Homeo_+(S^{2n-1}) \colon g^*S = S \}.
  \]
  By \cite{MR370615}, the universal Euler class is zero on $B\Homeo_{+,S}(S^{2n-1})^{\delta}$.
  The argument in the proof of Theorem \ref{thm:pont_vol_vanish} applied to Proposition \ref{prop:family_of_cochains} provides an alternative proof of this vanishing.
\end{remark}

\bibliographystyle{amsalpha}
\bibliography{references.bib}
\end{document}